\documentclass[11pt,a4paper]{amsart}

\usepackage{amsmath,amssymb,amsthm}
\usepackage[hmargin=26mm,vmargin=25mm]{geometry}
\usepackage{enumitem}
\usepackage{microtype}
\usepackage[hidelinks]{hyperref}
\hypersetup{pdftitle={New scattered pentanomials, quadrinomials, trinomials and maximum h-scattered subspaces},pdfauthor={Alessandro Giannoni}}

\newtheorem{theorem}{Theorem}[section]
\newtheorem{proposition}[theorem]{Proposition}
\newtheorem{lemma}[theorem]{Lemma}
\newtheorem{corollary}[theorem]{Corollary}
\theoremstyle{definition}
\newtheorem{example}[theorem]{Example}
\numberwithin{equation}{section}

\newcommand{\F}{\mathbb{F}}
\newcommand{\N}{\mathrm{N}}
\newcommand{\Tr}{\mathrm{Tr}}
\newcommand{\cA}{\mathcal{A}}
\newcommand{\cB}{\mathcal{B}}

\DeclareMathOperator{\Gal}{Gal}
\DeclareMathOperator{\GL}{GL}
\DeclareMathOperator{\Mat}{Mat}
\DeclareMathOperator{\supp}{supp}
\DeclareMathOperator{\diag}{diag}

\begin{document}

\title[Scattered polynomials and maximum $h$-scattered subspaces]{New scattered pentanomials, quadrinomials, trinomials and maximum $h$-scattered subspaces}

\author{Alessandro Giannoni}
\address{Dipartimento di Matematica e Applicazioni ``R. Caccioppoli'', Universit\`a degli Studi di Napoli Federico II, Napoli, Italy}
\email{alessandro.giannoni@unina.it}


\begin{abstract}
We study $\F_q$-subspaces of $\F_{q^n}^r$ parametrized by sums of iterates of a semilinear map $P$ with coefficients in $\F_{q^n}$. For $r=2$, $n=2t$ and $t\ge3$ we characterize when $\{uz+Pz\}$ is maximum scattered. For $t=3$ we recover known scattered trinomials and construct further inequivalent examples for every $q>2$. For $q>2$ and odd $t\ge5$ we construct scattered pentanomials whose graphs are not semilinearly equivalent to the graph of any polynomial with at most four terms. For $q>2$ and even $t\ge4$ we construct scattered quadrinomials whose graphs are semilinearly inequivalent to those of all monomials and binomials. If $q$ is odd or $t\equiv2\pmod4$, we also prove inequivalence to the quadrinomials of Giannoni, Grimaldi, Longobardi and Timpanella. For every $h\ge2$ we give explicit maximum $h$-scattered subspaces of $V(r,q^n)$ and the corresponding MRD codes whenever $n>h+1$, $(h+1)\mid rn$ and $r$ is sufficiently large. For $n=(h+1)t$ we prove semilinear inequivalence to the construction of Bartoli, Giannoni and Marino whenever $(h+1)\mid r$. If $\gcd(h+1,t)=1$ and $t\ge h+2$, our subspaces for $n=(h+1)t$ are indecomposable and hence inequivalent to any nontrivial direct sum.
\end{abstract}

\maketitle
\addtolength{\abovedisplayskip}{-2pt}
\addtolength{\belowdisplayskip}{-2pt}
\addtolength{\belowdisplayshortskip}{-1.3pt}

\section{Introduction}

Let $q$ be a prime power and let $V(r,q^n)=\F_{q^n}^r$. Following Csajb\'ok, Marino, Polverino and Zullo~\cite{CMPZ21}, an $\F_q$-subspace $U$ of $\F_{q^n}^r$ is \emph{$h$-scattered}, where $1\le h<r$, if it spans $\F_{q^n}^r$ over $\F_{q^n}$ and
$$
\dim_{\F_q}(U\cap W)\le h\qquad\text{for every $h$-dimensional $\F_{q^n}$-subspace $W$ of $\F_{q^n}^r$.}
$$
For $h=1$ these are the scattered subspaces of Blokhuis and Lavrauw~\cite{BL} that span $\F_{q^n}^r$ over $\F_{q^n}$. When $n\ge h+1$, an $h$-scattered subspace has dimension at most $rn/(h+1)$ over $\F_q$ (see~\cite{BL} for $h=1$,~\cite{CMPZ21} in general, and Lemma~\ref{lem:scalar}), and it is called \emph{maximum} if equality holds. Maximum $h$-scattered subspaces correspond to $\F_{q^n}$-linear MRD codes of minimum rank distance $n-h$~\cite{CMPZ17,ZZ,MNT}.

\subsection{Scattered polynomials}
For $r=2$ and $h=1$, a maximum scattered subspace of $\F_{q^n}^2$ has dimension $n$, and after a change of coordinates in $\GL(2,\F_{q^n})$ it is the graph
$$
U_f=\{(x,f(x)):x\in \F_{q^n}\}
$$
of a $q$-polynomial $f(X)=\sum_{i=0}^{n-1}a_iX^{q^i}\in \F_{q^n}[X]$. Such polynomials are called \emph{scattered}. By a result of Sheekey~\cite{She}, they give $\F_q$-linear MRD codes of $n\times n$ matrices over $\F_q$ with minimum distance $n-1$. We compare our constructions with the three families known for infinitely many extension degrees~\cite{Long,SZZ,GGLT}. These are the monomials of pseudoregulus type~\cite{BL,LMPT}, the binomials of Lunardon--Polverino type~\cite{LP,She}, and the quadrinomials of~\cite{LMTZ,LZ21,SZZ,GGLT}. Throughout, two $q$-polynomials are semilinearly equivalent if their graphs lie in the same $\Gamma\mathrm L(2,\F_{q^n})$-orbit.

The number of terms of $f$ depends on the choice of coordinates (see~\cite{LZ24} for a standard form). In particular, the shear $(x,y)\mapsto(x,y+cx)$ with $c\in\F_{q^n}$ changes $a_0$ arbitrarily.

Write $\supp^*(f)=\{i\in\{1,\ldots,n-1\}:a_i\ne0\}$ for the \emph{reduced support} of $f$. For an $\F_q$-subspace $U\subseteq\F_{q^n}^2$ equivalent to a graph, define the \emph{minimum support size}
$$
\mu(U)=\min\{|\supp^*(f)|:U_f=AU\text{ for some }A\in\GL(2,\F_{q^n})\}.
$$
Thus $\mu\le1$ for monomials, $\mu\le2$ for Lunardon--Polverino binomials and $\mu\le4$ for quadrinomials. Replacing $\GL$ by $\Gamma\mathrm L$ does not change $\mu$, since field automorphisms act only on the coefficients.

Let $n=2t$ and let $\ell$ be a positive integer coprime to $t$. For $M\in\GL(2,\F_{q^t})$ consider the semilinear map $P(z)=Mz^{q^\ell}$ on $\F_{q^t}^2$, where the power is taken entrywise. Its $t$-th iterate $P^t$ is $\F_{q^t}$-linear. We denote the characteristic polynomial of a square matrix $A$ by $\chi_A(X)=\det(XI-A)$. For $u\in\F_{q^n}\setminus\F_{q^t}$ put
\begin{equation}\label{eq:Wintro}
W(u,P)=\{uz+Pz:z\in \F_{q^t}^2\}\subseteq \F_{q^n}^2 .
\end{equation}

\begin{theorem}\label{thm:intro-criterion}
Let $t\ge3$. The subspace $W(u,P)$ is maximum scattered if and only if $\chi_{P^t}$ is irreducible over $\F_q$ and $\det(P^t)\ne\N_{q^{2t}/q}(u)$.
\end{theorem}

With respect to the decomposition $\F_{q^n}^2=u\F_{q^t}^2\oplus\F_{q^t}^2$ over $\F_{q^t}$, the subspace $W(u,P)$ is the graph of the map $u\F_{q^t}^2\to\F_{q^t}^2$, $uz\mapsto Pz$. For $t\ge3$, Theorem~\ref{thm:intro-mu} rules out semilinear equivalence of any maximum scattered $W(u,P)$ to the graph of a binomial, including those of the form $bX^{q^s}+X^{q^{s+t}}$ with $b\in\F_{q^n}^*$ studied in~\cite{CMPZ18}.

For odd $t$ we identify the $\F_{q^t}$-plane with $\F_{q^n}$ and take $P(z)=Cz^{q^{2s}}$ with $C\in\F_{q^n}^*$ and $\gcd(s,t)=1$. Let $E_1=\{v\in\F_{q^{2t}}^*:\N_{q^{2t}/q^t}(v)=1\}$. For an integer $j$, $\zeta\in \F_{q^n}^*$ and $\eta\in E_1\setminus\{-1\}$ with $\Delta=\zeta+\eta\zeta^{q^t}\ne0$, put
\begin{equation}\label{eq:pent-intro}
\begin{gathered}
\alpha=\frac{\zeta}{\Delta},\qquad \delta=\frac1{1+\eta},\qquad \kappa=\Bigl(\frac{\delta^{q^t}}{\Delta}\Bigr)^{q^{-j}},\\
p_{j,\zeta,\eta}(X)=\zeta\delta\alpha^{q^{t+j}}X^{q^j}+\zeta\delta\alpha^{q^j}X^{q^{t+j}}+\alpha\bigl(\delta^{q^{-j}}-\delta^{q^t}\bigr)X^{q^t}+\kappa\bigl(X^{q^{-j}}-X^{q^{t-j}}\bigr),
\end{gathered}
\end{equation}
where indices $i$ in $q^i$ are read modulo $2t$.

\begin{theorem}\label{thm:intro-pent}
Let $t\ge5$ be odd, let $s$ be coprime to $t$ and $j=2s$. Let $\zeta,\eta$ be as above.
\begin{enumerate}[label=\textup{(\alph*)}]
\item The polynomial $p_{j,\zeta,\eta}$ is scattered if and only if $\N_{q^{2t}/q}(\zeta)\ne1$ and $\N_{q^{2t}/q^2}(\eta)\ne-1$.
\item If $p_{j,\zeta,\eta}$ is scattered, then $\mu(U_{p_{j,\zeta,\eta}})=5$ when $\N_{q^{2t}/q^2}(\eta)\ne1$, and $\mu(U_{p_{j,\zeta,\eta}})=4$ otherwise.
\item If $q>2$ and $\gamma$ is a primitive element of $\F_{q^n}$, then $\zeta=\gamma$ and $\eta=\gamma^{q^t-1}$ satisfy the conditions in \textup{(a)} and $\N_{q^{2t}/q^2}(\eta)\ne1$.
\end{enumerate}
\end{theorem}

Thus, for every odd $t\ge5$ and every $q>2$, part~(c) gives scattered pentanomials semilinearly inequivalent to every $q$-polynomial with at most four terms. This excludes all three families above. The next result determines $\mu$ for every maximum scattered space~\eqref{eq:Wintro} with $t\ge3$.

\begin{theorem}\label{thm:intro-mu}
Let $t\ge3$, let $W(u,P)$ be maximum scattered and let $B\in\F_{q^2}\setminus\F_q$ be a root of $\chi_{P^t}$. If $t=3$, then $\mu(W(u,P))=3$. For $t\ge4$, we have $\mu(W(u,P))=5$ if $t$ is odd and $B+B^q\ne0$, and $\mu(W(u,P))=4$ otherwise. Whenever $\mu(W(u,P))=4$, $W(u,P)$ is $\GL(2,\F_{q^{2t}})$-equivalent to the graph of a quadrinomial
$$
F_{j,u,c}(X)=\Tr(u^{q^t}X)^{q^j}+cu^{q^t}\Tr(X)^{q^{-j}},\qquad \Tr(X)=X+X^{q^t},
$$
with $c\in\F_{q^t}^*$ and $\gcd(j,t)=1$. For any such $j,u,c$, the polynomial $F_{j,u,c}$ is scattered if and only if $\N_{q^t/q}(c)\ne1$ and the equation $X^{q^j+1}=-cu^{q^t+1}$ has no solution in $\F_{q^t}$.
\end{theorem}

For even $t\ge4$, $\mu=4$ excludes monomials and binomials. We compare the kernels of the two semilinear components to distinguish our quadrinomials from those of~\cite{GGLT}. For $q>2$ with $q$ odd or $t\equiv2\pmod4$, Corollary~\ref{cor:even-new} excludes all three families for an explicit choice of $u,c$.

For $t=3$, the spaces $W(u,P)$ recover the main trinomial families in~\cite{CMZ,MMZ,BLMT} and the degree-six quadrinomials in~\cite[Theorem~1.1]{GGLT}. They also yield new trinomials.

\begin{theorem}\label{thm:intro-tri}
For every $q>2$ there is a scattered trinomial $f(X)=a_1X^q+a_3X^{q^3}+a_5X^{q^5}$ over $\F_{q^6}$ with $\mu(U_f)=3$ such that every $q$-polynomial semilinearly equivalent to $f$ has a nonzero coefficient at $X^{q^3}$. Moreover, $f$ is semilinearly inequivalent to all polynomials of the forms
$$
 X^{q^s}\pm X^{q^3}+cX^{q^{6-s}},\qquad
 X^{q^s}+cX^{q^3}+c^2X^{q^{6-s}}\qquad(s\in\{1,5\},\ c\in\F_{q^6}).
$$
For $q\ge7$, such graphs $U_f$ represent at least $q^3(q^2-3q-26)/2$ distinct $\GL(2,\F_{q^6})$-orbits.
\end{theorem}

This excludes the degree-six families in~\cite{Long} and all three degree-six forms in~\cite[Table~1]{MMZ}.

\subsection{Sums of iterates for every \texorpdfstring{$h$}{h}}
Csajb\'ok, Marino, Polverino and Zullo~\cite[Theorem~2.6]{CMPZ21} showed that if $n\ge h+1$ and $(h+1)\mid r$, the direct sum of $r/(h+1)$ copies of $\{(x,x^q,\dots,x^{q^h}):x\in\F_{q^n}\}$ is maximum $h$-scattered. Bartoli, Giannoni and Marino~\cite{BGM} constructed another family for $(h+1)\mid r$ and $r\ge3(h+1)$. This leaves the existence question for $(h+1)\mid rn$ with $(h+1)\nmid r$. For $n\ge h+3$, the duality of~\cite{CMPZ21} between maximum $h$-scattered subspaces of $V(r,q^n)$ and maximum $(n-h-2)$-scattered subspaces of $V(rn/(h+1)-r,q^n)$ gives existence in some of these cases. For $h=2$ and $n=6$, existence for all $r\ge3$ was proved in~\cite{BGGMN}, after~\cite{BGGM} had proved it for $r\ne5$ and $q$ an odd power of $2$, through a construction in $V(4,q^6)$. Giannoni and Neri~\cite{GN} proved existence for every $q$ whenever $n\ge h+2$, $(h+1)\mid rn$ and
\begin{equation}\label{eq:GN}
r\ge\frac{h+1}{\gcd(h+1,n)}\bigl(h(n-h-2)+1\bigr).
\end{equation}
If $(n-h-1)\mid(h+1)$, their argument gives dimension $\lfloor rn/(h+1)\rfloor$ even without $(h+1)\mid rn$~\cite[Theorem~1.2]{GN}. For $n=(h+1)t$ this occurs when $t=2$.

Scaling~\eqref{eq:Wintro} by $u^{-1}$ gives the image of $I+u^{-1}P$. For $n=(h+1)t$ and $D\ge0$ put
\begin{equation}\label{eq:Ub-intro}
U_b(P)=\Bigl\{\sum_{i=0}^Db_iP^iz:z\in \F_{q^t}^r\Bigr\}\subseteq\F_{q^n}^r,\qquad b_i\in \F_{q^n},
\end{equation}
where $P(z)=Mz^q$ on $\F_{q^t}^r$ with $M\in\GL(r,\F_{q^t})$. The domain has dimension $rt=rn/(h+1)$ over $\F_q$. Vector coefficients cover $(h+1)\nmid n$ (Section~\ref{sec:iterates}).

We call $P$ \emph{irreducible} if it has no nonzero proper invariant $\F_{q^t}$-subspace. Varying $D$ for irreducible $P$ recovers the auxiliary field model of~\cite{GN}. For $n=(h+1)t$ and $\gcd(h+1,t)=1$, the minimum $r$ required by the explicit construction below exceeds the probabilistic bound in~\eqref{eq:GN} by $h(2h+3)$, independently of $t$.

\begin{theorem}\label{thm:intro-explicit}
Let $h,t\ge2$ with $\gcd(h+1,t)=1$ and $n=(h+1)t$. Let $\beta\in\F_{q^{h+1}}$ have degree $h+1$ over $\F_q$. Suppose $P(z)=Mz^q$ is irreducible on $\F_{q^t}^r$, with $M\in\GL(r,\F_{q^t})$. If $r>h(h+1)(t+1)$, then
$$
\Bigl\{\sum_{i=0}^{h}\bigl(P^t-\beta^{q^i}I\bigr)^{-1}P^iz:\ z\in \F_{q^t}^r\Bigr\}\subseteq\F_{q^n}^r
$$
is maximum $h$-scattered.
\end{theorem}

Here $P^t$ denotes the matrix $MM^{(q)}\cdots M^{(q^{t-1})}\in\GL(r,\F_{q^t})$ acting on $\F_{q^n}^r$, with powers in parentheses taken entrywise. Theorem~\ref{thm:explicit} allows arbitrary $\gcd(h+1,t)$, and Corollary~\ref{cor:explicit-general} covers $(h+1)\mid rn$ by restriction of scalars. The $\F_{q^n}$-linear endomorphisms preserving the subspace in Theorem~\ref{thm:intro-explicit} contain a field of order $q^r$. For $(h+1)\mid r$ this gives semilinear inequivalence to the family of~\cite{BGM} (Proposition~\ref{prop:BGM}). For $t\ge h+2$ the algebra equals this field (Theorem~\ref{thm:endo-explicit}), proving indecomposability and thus excluding the direct sum construction of~\cite{CMPZ21}. Corollary~\ref{cor:mrd} gives the associated MRD codes.

Section~\ref{sec:prelim} covers the preliminaries. Sections~\ref{sec:plane} and~\ref{sec:polys} prove Theorems~\ref{thm:intro-criterion} to~\ref{thm:intro-tri} and compare our polynomials with known families. Section~\ref{sec:iterates} treats the construction and equivalence of maximum $h$-scattered subspaces.

\section{Preliminaries}\label{sec:prelim}

Equivalence in $\F_{q^n}^r$ is given by $z\mapsto Az$, $A\in\GL(r,\F_{q^n})$. Semilinear equivalence allows $z\mapsto Az^\sigma$ with $\sigma\in\operatorname{Aut}(\F_{q^n})$. Automorphisms act entrywise on vectors and matrices. We allow negative indices in $x^{q^i}$ and use the independence of distinct field automorphisms, also with matrix coefficients. By the Moore determinant criterion~\cite[Lemma~3.51]{LN}, if $x_1,\dots,x_s$ are independent over $\F_Q$, then $(x_j^{Q^{i+i_0}})_{0\le i<s,\,1\le j\le s}$ is invertible for all $i_0\in\mathbb Z$.

\begin{lemma}\label{lem:scalar}
Let $n,r\ge h+1$ and $U\subseteq\F_{q^n}^r$ be an $\F_q$-subspace. If $U$ is $h$-scattered, then $\sum_{j=1}^{h+1}v_jU$ is direct for every $\F_q$-independent tuple $(v_1,\dots,v_{h+1})$ in $\F_{q^n}$. Conversely, if $\dim_{\F_q}U=rn/(h+1)$ and all these sums are direct, then $U$ is maximum $h$-scattered.
\end{lemma}

\begin{proof}
In a relation $\sum_{i=1}^s v_i u_i=0$ with $v_i\in\F_{q^n}^*$ and $u_i\in U\setminus\{0\}$, suppose one of the two families is $\F_q$-independent. Expand the other as coordinate columns in a basis of its $\F_q$-span and regroup. Both new families are independent over $\F_q$, since the coordinate matrix has full row rank. Thus directness excludes exactly the relations of length at most $h+1$ with independent $u_i$, by extending independent scalars to an $(h+1)$-tuple when needed. For spanning $U$ this is $h$-scatteredness, as the $u_i$ can likewise be extended to $h+1$ independent vectors of $U$. Directness gives $(h+1)\dim_{\F_q} U\le rn$, and equality forces $\sum_j v_j U=\F_{q^n}^r$, hence spanning.
\end{proof}

\subsection{Irreducible semilinear maps}
For $t\ge2$ and $\gcd(\ell,t)=1$, the map $\theta(x)=x^{q^\ell}$ generates $\Gal(\F_{q^t}/\F_q)$. An invertible $\theta$-semilinear map of $\F_{q^t}^R$ has the form $P(z)=Mz^\theta=Mz^{q^\ell}$ with $M\in\GL(R,\F_{q^t})$. It is \emph{irreducible} if it has no nonzero proper invariant $\F_{q^t}$-subspace. The matrix $B=P^t=MM^\theta\cdots M^{\theta^{t-1}}$ satisfies $BM=MB^\theta$. Thus $B$ and $B^\theta$ are similar, so $\chi_{P^t}$ has coefficients fixed by $\theta$ and belongs to $\F_q[X]$. The same holds on any $P$-invariant subspace. We recall the following description (cf.~\cite{Dem}).

\begin{lemma}\label{lem:irred}
Let $R\ge2$ and let $P$ be an invertible $\theta$-semilinear map of $\F_{q^t}^R$.
\begin{enumerate}[label=\textup{(\roman*)}]
\item $P$ is irreducible if and only if $\chi_{P^t}$ is irreducible over $\F_q$.
\item Every monic irreducible $p\in \F_q[X]$ of degree $R$ is $\chi_{P^t}$ for some $P$, and two such maps with the same $p$ are conjugate under $\GL(R,\F_{q^t})$.
\item If $P$ is irreducible, the centralizer of $P$ in $\Mat_R(\F_{q^t})$ is the field $\F_q[P^t]\cong\F_{q^R}$.
\item If $P$ is irreducible, $K=\F_q[P^t]$ and $\cB=\F_{q^t}\otimes_{\F_q}K$, then there are an $\F_{q^t}$-linear isomorphism $\cB\to \F_{q^t}^R$ and a unit $c\in\cB$ which identify $P$ with $z\mapsto c\,\theta(z)$, where $\theta(x\otimes y)=x^{q^\ell}\otimes y$. Then $P^t$ is multiplication by $\N(c)=\prod_{i=0}^{t-1}\theta^i(c)\in K$.
\end{enumerate}
\end{lemma}

\begin{proof}
If $\chi_{P^t}$ is irreducible over $\F_q$, a nonzero proper invariant subspace would give a proper factor in $\F_q[X]$, so $P$ is irreducible.

Assume that $P$ is irreducible. A nonzero element of $K=\F_q[P^t]$ commutes with $P$, so its kernel is a $P$-invariant $\F_{q^t}$-subspace, hence zero. Thus $K$ is a field. Let $\alpha\in K$ be the element $P^t$ and let $\cB=\F_{q^t}\otimes_{\F_q}K$, with $\theta$ acting on $\F_{q^t}$ and trivially on $K$. Its fixed algebra is $K$. The algebra $\cB$ is a product of fields, and $\theta$ permutes the factors transitively because $K$ has no nontrivial idempotents. In particular, $\cB$ has no $\theta$-stable ideals other than $0$ and $\cB$. If there are $d$ factors, the return map $\theta^d$ of a chosen factor has fixed field the projection of $K$ and order $t/d$. Taking $c$ equal to $1$ on the other factors shows that $\N$ maps $\cB^*$ onto $K^*$, and counting gives
\begin{equation}\label{eq:H90}
\ker\N=\{\theta(w)/w:w\in\cB^*\}.
\end{equation}
The actions of $\F_{q^t}$ and of $K$ on $\F_{q^t}^R$ commute, so $\F_{q^t}^R$ is a $\cB$-module and $P(bz)=\theta(b)Pz$. Choose $c$ with $\N(c)=\alpha$ and put $J=c^{-1}P$. Then $J^t=1$. For $z\ne0$, by the independence of the automorphisms $\theta^i$ of $\F_{q^t}$, one of the vectors $\sum_{i=0}^{t-1}J^i(\lambda z)$ with $\lambda\in \F_{q^t}$ is nonzero. Call it $w$, so that $Jw=w$. The kernel of $b\mapsto bw$ is a $\theta$-stable ideal of $\cB$, hence zero, and the image is a nonzero $P$-invariant $\F_{q^t}$-subspace, hence $\F_{q^t}^R$. Thus $b\mapsto bw$ is an isomorphism, $[K:\F_q]=R$, and $P$ corresponds to $b\mapsto c\,\theta(b)$. Multiplication by $\alpha$ on $\cB$ has characteristic polynomial equal to the minimal polynomial of $\alpha$ over $\F_q$, which proves~(i).

Conversely, for $p$ as in~(ii) put $K=\F_q[X]/(p)$ with $\alpha$ the class of $X$, choose $c$ with $\N(c)=\alpha$ and take $z\mapsto c\,\theta(z)$ on $\cB$. By~\eqref{eq:H90} any two choices of $c$ differ by $\theta(w)/w$, and multiplication by $w$ conjugates one map into the other. Finally, an $\F_{q^t}$-linear map commuting with $P^t$ is multiplication by an element of $\cB$, and it commutes with $P$ exactly when this element is fixed by $\theta$, that is, lies in $K$.
\end{proof}

\section{A scatteredness criterion in the plane}\label{sec:plane}

Here and in Section~\ref{sec:polys}, let $t\ge3$ and $n=2t$. Recall that $\Tr(z)=z+z^{q^t}$ is the trace from $\F_{q^{2t}}$ to $\F_{q^t}$. The map $v\mapsto v^{1-q^t}$ sends $\F_{q^{2t}}^*$ onto the norm-one group $E_1$ with kernel $\F_{q^t}^*$. Let $\theta(x)=x^{q^\ell}$ on $\F_{q^t}$, where $\gcd(\ell,t)=1$. For $M\in\GL(2,\F_{q^t})$ and $z\in\F_{q^t}^2$ put $P(z)=Mz^\theta$. Then
$$
P^t=MM^\theta\cdots M^{\theta^{t-1}},\qquad \det(P^t)=\N_{q^t/q}(\det M),
$$
and $\chi_{P^t}\in\F_q[X]$. For $z=(z_1,z_2)$ and $w=(w_1,w_2)$ in $\F_{q^{2t}}^2$ write $[z,w]=z_1w_2-z_2w_1$. For $u\in\F_{q^{2t}}\setminus\F_{q^t}$, the map $\F_{q^t}^2\to\F_{q^{2t}}^2$, $z\mapsto uz+Pz$, is injective, so $\dim_{\F_q}W(u,P)=2t$.

\begin{proof}[Proof of Theorem~\ref{thm:intro-criterion}]
Put $\mathfrak m=\det M$, $a_0=\N_{q^{2t}/q^t}(u)$ and $b_0=\Tr(u)$, so that $u^2=b_0u-a_0$. For $z,w\in \F_{q^t}^2$ and $v=[z,w]$ we have $[Pz,Pw]=\mathfrak m v^\theta$, hence
\begin{equation}\label{eq:det-plane}
[uz+Pz,uw+Pw]=\mathfrak mv^\theta-a_0v+u\bigl(b_0v+[Pz,w]+[z,Pw]\bigr).
\end{equation}
Call $z,w$ a collision if they are $\F_q$-independent and both components of~\eqref{eq:det-plane} vanish. Since $\{1,u\}$ is a basis of $\F_{q^{2t}}$ over $\F_{q^t}$, $W(u,P)$ is scattered exactly when there are no collisions.

Suppose $v=0$. Then $w=\lambda z$ with $z\ne0$ and $\lambda\in \F_{q^t}\setminus \F_q$, and the coefficient of $u$ equals $(\lambda^\theta-\lambda)[z,Pz]$. Thus a collision with $v=0$ exists exactly when $P$ has an invariant line or, equivalently by Lemma~\ref{lem:irred}(i), when $\chi_{P^t}$ is reducible over $\F_q$.

Assume now that $\chi_{P^t}$ is irreducible over $\F_q$. For $v\ne0$ the first component vanishes if and only if $v^\theta/v=a_0/\mathfrak m$. Since the image of $x\mapsto x^\theta/x$ on $\F_{q^t}^*$ is the kernel of $\N_{q^t/q}$, this equation is solvable if and only if $\N_{q^t/q}(a_0)=\N_{q^t/q}(\mathfrak m)$, that is, $\N_{q^{2t}/q}(u)=\det(P^t)$. So if $\det(P^t)\ne\N_{q^{2t}/q}(u)$, there are no collisions.

Suppose now that $\det(P^t)=\N_{q^{2t}/q}(u)$. As $P$ fixes no line, any nonzero $e\in\F_{q^t}^2$ gives a basis $e,Pe$ in which $P(x,y)=(a y^\theta,x^\theta+b y^\theta)$ with $a\in\F_{q^t}^*$ and $b\in\F_{q^t}$. Now $\mathfrak m=-a$, so choose $v\ne0$ with $-a v^\theta=a_0v$. For $x\in\F_{q^t}^*$ and $\lambda\in\F_{q^t}$ set $z=(1/x,0)$ and $w=(\lambda/x,vx)$. Then $[z,w]=v$ and the coefficient of $u$ in~\eqref{eq:det-plane} vanishes precisely when
$$
\lambda^\theta-\lambda=-b_0v\,xx^\theta-bv^\theta(x^\theta)^2.
$$
By $\F_q$-linearity of $x\mapsto x^\theta$, the trace to $\F_q$ of the right-hand side is a quadratic form in $t$ variables. By the Chevalley--Warning theorem, every quadratic form in at least three variables over a finite field has a nontrivial zero. Since $t\ge3$, we can choose $x\ne0$ making the trace zero. The image of $\lambda\mapsto\lambda^\theta-\lambda$ is the trace-zero hyperplane, so some $\lambda$ gives a collision.
\end{proof}

For $q=2$, both $\det(P^t)$ and $\N_{q^{2t}/q}(u)$ equal $1$, so no $W(u,P)$ is scattered.

\section{New scattered polynomials}\label{sec:polys}

We keep the notation of Section~\ref{sec:plane} and identify each $\F_q$-linear map on $\F_{q^{2t}}$ with its unique $q$-polynomial of $q$-degree less than $2t$. We call $i$ the index of $X^{q^i}$ and read it modulo $2t$.

\subsection{Minimum support}
Let $a=(a_1,a_2)$ be the first row of $A\in\GL(2,\F_{q^{2t}})$. Its \emph{rank} is the dimension of $\langle a_1,a_2\rangle_{\F_{q^t}}$ over $\F_{q^t}$, equivalently the rank of the $\F_{q^t}$-linear map $\F_{q^t}^2\to\F_{q^{2t}}$, $z\mapsto az$. If the projection $\F_{q^t}^2\to\F_{q^{2t}}$, $z\mapsto a(uz+Pz)$, is bijective, then $AW(u,P)=U_f$ for some $q$-polynomial $f$ on $\F_{q^{2t}}$. Rescaling $a$ and choosing any independent second row replaces $f(X)$ by $\lambda f(\nu X)+cX$ with $\lambda,\nu\in\F_{q^{2t}}^*$ and $c\in\F_{q^{2t}}$, preserving $\supp^*(f)$.

\begin{lemma}\label{lem:projection}
Let $t\ge3$, let $W(u,P)$ be maximum scattered and let $a$ be a nonzero row.
\begin{enumerate}[label=\textup{(\roman*)},beginpenalty=10000]
\item If $a$ has rank one, the projection is bijective. The reduced support has size four if $P^2$ fixes $\ker a\subset \F_{q^t}^2$. Otherwise it has size five and contains $t$.
\item If $a$ has rank two and the projection is bijective, the reduced support contains $t$ and meets every nonzero residue class modulo $t$. In particular, it has size at least $t$.
\end{enumerate}
\end{lemma}

\begin{proof}
(i) Scale $a$ to have entries in $\F_{q^t}$ and take $x=az$, $y=(aPz)^{\theta^{-1}}$ as coordinates over $\F_{q^t}$. They are independent since $P$ has no invariant line. In these coordinates
$$
 P(x,y)=(y^\theta,d x^\theta+e y^\theta),\qquad
 X=ux+y^\theta,\qquad Y=uy+d x^\theta+e y^\theta
$$
with $d\in \F_{q^t}^*$ and $e\in \F_{q^t}$. The projection onto $X$ is bijective, with
$$
 x=\frac{X-X^{q^t}}{u-u^{q^t}},\qquad y^\theta=\frac{uX^{q^t}-u^{q^t}X}{u-u^{q^t}}.
$$
The terms $uy$ and $d x^\theta$ give the four distinct indices $-\ell,t-\ell,\ell,t+\ell$. The term $e y^\theta$ contributes index $t$ exactly when $e\ne0$, whereas $P^2$ fixes $\ker a$ (the $y$-axis) exactly when $e=0$.

(ii) Identify $\F_{q^t}^2$ with $\F_{q^{2t}}$ via $x=az$. The map $T\colon\F_{q^{2t}}\to\F_{q^{2t}}$ given by $Tx=u^{-1}aPz$ is invertible and $\theta$-semilinear over $\F_{q^t}$. In the induced basis its matrix is the product of the matrix of multiplication by $u^{-1}$ and $M$. The former has determinant $u^{-(q^t+1)}$ over $\F_{q^t}$, so
\begin{equation}\label{eq:detT}
 \det_{\F_{q^t}}(T^t)=\det_{\F_{q^t}}(P^t)/\N_{q^{2t}/q}(u)\ne1
\end{equation}
by Theorem~\ref{thm:intro-criterion}. As $a$ has rank two, the independent rows $a/u$ and $(a/u)^{q^t}$ give
$$
 X=x+Tx,\qquad Y=X^{q^t}+(u^{1-q^t}-1)x^{q^t}.
$$
Write $H=(I+T)^{-1}=\sum_{i=0}^{t-1}H_i$, where $H_i$ collects the two possible indices congruent to $i\ell$ modulo $t$, so it is $\theta^i$-semilinear over $\F_{q^t}$. Comparing components in $H(I+T)=I$ gives
$$
 H_i=H_0(-T)^i\quad(0\le i<t),\qquad H_0\bigl(I-(-T)^t\bigr)=I.
$$
Each $H_i$ is invertible. Raising $H_i(X)$ to the $q^t$-th power shifts the indices by $t$, so the terms with $i>0$ account for all nonzero classes modulo $t$. Write $Q=q^t$ and $H_0(X)=\alpha X+\beta X^Q$. If the coefficient of $X^Q$ in $Y$ vanished, then $1+(u^{1-Q}-1)\alpha^Q=0$, so $\alpha=u/(u-u^Q)$ and $\alpha-1=-\alpha^Q$. After extending scalars to $\F_{Q^2}$, the matrix of $H_0$ in the coordinates $(X,X^Q)$ has rows $(\alpha,\beta)$ and $(\beta^Q,\alpha^Q)$. Thus
$$
 \det(H_0-I)=(\alpha-1)^{Q+1}-\beta^{Q+1}=\alpha^{Q+1}-\beta^{Q+1}=\det H_0.
$$
But $H_0-I=H_0(-T)^t$ and $\det((-T)^t)=\det(T^t)\ne1$ by~\eqref{eq:detT}, a contradiction.
\end{proof}

\subsection{Minimum support size and quadrinomials}
\begin{proof}[Proof of Theorem~\ref{thm:intro-mu}]
By Lemma~\ref{lem:projection}, $\min\{4,t\}\le\mu\le5$, the upper bound coming from $a=(1,0)$. For odd $t$ the rank-two bound is sharp. The matrix of $P^t$ preserves $W(u,P)$ since $P^t$ commutes with $P$. Over $\F_{q^{2t}}$ it is conjugate to $\diag(B,B^q)$. In these coordinates the subspace meets each axis trivially, since a nonzero intersection would contain an $\F_{q^2}$-line. Thus it is a graph $U_f$ with $f(Bx)=B^qf(x)$, so only odd indices occur. The first row of the coordinate change is a left eigenvector and has rank two since $B\notin\F_{q^t}$. By Lemma~\ref{lem:projection}(ii) all $t$ odd indices occur. In particular $\mu=3$ for $t=3$.

Assume $t\ge4$. If $P^2$ fixes a line, a rank-one row with that kernel gives $\mu=4$. For $t\ge5$, four terms force rank one, so the converse follows from~(i).

For odd $t$, including $t=3$, the automorphism $\theta^2$ generates $\Gal(\F_{q^t}/\F_q)$. Thus Lemma~\ref{lem:irred}(i) applied to $P^2$ gives an invariant line precisely when $\chi_{P^{2t}}=(X-B^2)(X-B^{2q})$ is reducible over $\F_q$. As $B\in\F_{q^2}\setminus\F_q$, this is equivalent to $B+B^q=0$. If $t$ is even, $P^t$ has two distinct eigenlines over $\F_{q^t}$. The map $P$ permutes them since it commutes with $P^t$, and fixes neither. Hence $P^2$ fixes both, and these are its only invariant lines since $P^t=(P^2)^{t/2}$.

Whenever $P^2$ fixes $\F_{q^t}e_1$, take $e_1,Pe_1$ as a basis. Choose $1\le j<t$ with $j\equiv-\ell\pmod t$. Then $\theta(x)=x^{q^{-j}}$ on $\F_{q^t}$, so $P(x,y)=(dy^{q^{-j}},x^{q^{-j}})$ for some $d\in \F_{q^t}^*$. Interchanging the coordinates of $W(u,P)$, dividing the second by $u$ and replacing $x$ by $x^{q^j}$ gives the graph of
\begin{equation}\label{eq:trace-map}
 f(x+uy)=x^{q^j}+wy^{q^{-j}},\qquad w=d/u,\quad x,y\in \F_{q^t} .
\end{equation}
For $c=-d/u^{q^t+1}$, the identity $(u-u^{q^t})X=-\Tr(u^{q^t}X)+u\Tr(X)$ gives $F_{j,u,c}(X)=-f((u-u^{q^t})X)$.

Conversely, for any such $j,u,c$ put $d=-cu^{q^t+1}$ and take $P(x,y)=(dy^{q^{-j}},x^{q^{-j}})$ on $\F_{q^t}^2$. The axes are exchanged, and the line through $(x,1)$ with $x\ne0$ is invariant precisely when $d=x x^{q^{-j}}$, equivalently $d=y^{q^j+1}$ with $y=x^{q^{-j}}$. Also $\det(P^t)=\N_{q^t/q}(-d)=\N_{q^t/q}(c)\N_{q^{2t}/q}(u)$. The criterion follows from Theorem~\ref{thm:intro-criterion}.
\end{proof}

\subsection{Pairs of binomials}
For $1\le j<2t$, $\zeta\in\F_{q^{2t}}^*$ and $\eta\in E_1$ with $\Delta=\zeta+\eta\zeta^{q^t}\ne0$, define $\F_q$-linear maps $P_1,Q_1$ on $\F_{q^{2t}}$ and a subspace $U_{j,\zeta,\eta}$ by
\begin{equation}\label{eq:pair}
P_1z=z+\zeta z^{q^j},\quad Q_1z=z^{q^t}-\frac\zeta\eta z^{q^{t+j}},\quad U_{j,\zeta,\eta}=\{(P_1z,Q_1z):z\in\F_{q^{2t}}\}\subseteq\F_{q^{2t}}^2.
\end{equation}
Equivalently, $Q_1z=(z+bz^{q^j})^{q^t}$ with $b=-\eta\zeta^{q^t}$, so $b^{q^t+1}=\zeta^{q^t+1}$ and $b\ne\zeta$.

\begin{proposition}\label{prop:pair}
The subspace $U_{j,\zeta,\eta}$ is maximum scattered if and only if
\begin{equation}\label{eq:B14}
\gcd(j,t)=1,\qquad \N_{q^{2t}/q}(\zeta)\ne(-1)^j,\qquad -\eta\notin E_1^{q^j-1}.
\end{equation}
Suppose $\gcd(j,t)=1$ and choose $u\in\F_{q^{2t}}\setminus\F_{q^t}$ with $u^{1-q^t}=-\eta\zeta^{q^t-1}$. On the $\F_{q^t}$-plane $\F_{q^{2t}}$ put $P(z)=\zeta uz^{q^j}$. Then $P(\lambda z)=\lambda^{q^j}P(z)$ for $\lambda\in\F_{q^t}$, and $U_{j,\zeta,\eta}$ is $\GL(2,\F_{q^{2t}})$-equivalent to $W(u,P)$. More precisely,
\begin{enumerate}[label=\textup{(\roman*)}]
\item If $j$ is even, then $t$ is odd, $P^t$ is multiplication by $B=\N_{q^{2t}/q^2}(\zeta u)\in\F_{q^2}^*$, and $\N_{q^{2t}/q^2}(\eta)=-B/B^q$.
\item If $j$ is odd, then $\chi_{P^t}=X^2-\N_{q^{2t}/q}(\zeta u)$.
\end{enumerate}
\end{proposition}

\begin{proof}
If $d=\gcd(j,t)>1$, the subspace is $\F_{q^d}$-linear and cannot be maximum scattered. Otherwise $-\eta\zeta^{q^t-1}\in E_1\setminus\{1\}$, so $u$ exists. Put $C=\zeta u$, whence $C^{1-q^t}=-\eta$. In a basis $1,\xi$ of $\F_{q^{2t}}$ over $\F_{q^t}$, the matrix $\bigl(\begin{smallmatrix}1&\xi\\1&\xi^{q^t}\end{smallmatrix}\bigr)\in\GL(2,\F_{q^{2t}})$ takes the coordinate vector of $z$ to $(z,z^{q^t})^{\mathsf T}$. It sends $W(u,P)$ onto
$$
 \{(uz+Cz^{q^j},uz^{q^t}+C^{q^t}z^{q^{t+j}}):z\in\F_{q^{2t}}\}=uU_{j,\zeta,\eta}.
$$
For $z\in\F_{q^{2t}}^*$ the line $\F_{q^t}z$ is $P$-invariant precisely when $Cz^{q^j-1}\in\F_{q^t}$, equivalently $-\eta=(z^{q^t-1})^{q^j-1}$. This gives the last condition in~\eqref{eq:B14}.

For even $j$, the map $x\mapsto x^{q^j}$ generates $\Gal(\F_{q^{2t}}/\F_{q^2})$. Hence $P^t$ is multiplication by $B=\N_{q^{2t}/q^2}(C)$, with determinant $B^{q+1}=\N_{q^{2t}/q}(C)$. Taking norms in $\eta=-C^{1-q^t}$ gives~(i). Thus $P$ is irreducible exactly when $B\notin\F_q$, equivalently $\N_{q^{2t}/q^2}(\eta)\ne-1$.

For odd $j$, the map $x\mapsto x^{q^j}$ generates $\Gal(\F_{q^{2t}}/\F_q)$, so $P^t$ is a nonzero multiple of $x\mapsto x^{q^t}$ and $P^{2t}$ is multiplication by $\N_{q^{2t}/q}(C)$. Since $P^t$ is not scalar, this proves~(ii). In both cases $\det(P^t)=(-1)^j\N_{q^{2t}/q}(C)$, and Theorem~\ref{thm:intro-criterion} gives~\eqref{eq:B14}.
\end{proof}

\subsection{Pentanomials}
For $j,\zeta,\eta,\Delta$ as above with $\eta\ne-1$, define $\alpha,\delta,\kappa$ and $p_{j,\zeta,\eta}$ by~\eqref{eq:pent-intro}. From $\Delta^{q^t}=\zeta^{q^t}+\zeta/\eta=\Delta/\eta$ we get
$$
\alpha^{q^t}=\eta\zeta^{q^t}/\Delta=1-\alpha,\qquad \delta^{q^t}=\eta/(1+\eta)=1-\delta,
$$
and $\delta^{q^t}/\Delta\in\F_{q^t}^*$, so $\kappa\in\F_{q^t}^*$. If $\gcd(j,t)=1$, the indices $j,t+j,-j,t-j$ are distinct and the corresponding coefficients of $p_{j,\zeta,\eta}$ are nonzero.

\begin{proposition}\label{prop:pent}
With $P_1,Q_1$ as in~\eqref{eq:pair}, the map $P_1+Q_1$ is bijective on $\F_{q^{2t}}$ and, for $X=(P_1+Q_1)z$,
\begin{equation}\label{eq:B20}
P_1z=p_{j,\zeta,\eta}(X)+\bigl(\alpha^{q^t}\delta^{q^{-j}}+\alpha\delta^{q^t}\bigr)X\qquad(z\in\F_{q^{2t}}).
\end{equation}
Consequently $U_{p_{j,\zeta,\eta}}$ is $\GL(2,\F_{q^{2t}})$-equivalent to $U_{j,\zeta,\eta}$, and $p_{j,\zeta,\eta}$ is scattered if and only if~\eqref{eq:B14} holds.
\end{proposition}

\begin{proof}
Put $Y=\Tr(z)$ and $Z=z^{q^j}-\eta^{-1}z^{q^{t+j}}$. Then $X=Y+\zeta Z$ and $Z^{q^t}=-\eta Z$ since $\eta^{q^t}=\eta^{-1}$. Hence $X^{q^t}=Y-\eta\zeta^{q^t}Z$, giving
$$
Z=\frac{X-X^{q^t}}{\Delta},\qquad Y=\alpha^{q^t}X+\alpha X^{q^t},\qquad z^{q^j}=\delta Y^{q^j}+\delta^{q^t}Z,
$$
where the last identity follows from $\delta+\delta^{q^t}=1$ and $\delta^{q^t}/\eta=\delta$. If $X=0$, then $Y=Z=0$, so $z=0$. Thus $P_1+Q_1$ is bijective. Raising the last identity to the $q^{-j}$-th power gives
$$
z=\delta^{q^{-j}}\bigl(\alpha^{q^t}X+\alpha X^{q^t}\bigr)+\kappa\bigl(X^{q^{-j}}-X^{q^{t-j}}\bigr),
$$
and adding $\zeta z^{q^j}=\zeta\delta Y^{q^j}+\alpha\delta^{q^t}(X-X^{q^t})$ gives~\eqref{eq:B20}. The $\F_{q^{2t}}$-linear map $(x,y)\mapsto(x+y,x)$ sends $U_{j,\zeta,\eta}$ to $\{((P_1+Q_1)z,P_1z):z\in\F_{q^{2t}}\}$, and a shear then gives $U_{p_{j,\zeta,\eta}}$. Proposition~\ref{prop:pair} concludes the proof.
\end{proof}

\begin{proof}[Proof of Theorem~\ref{thm:intro-pent}]
For $j=2s$, Propositions~\ref{prop:pair} and~\ref{prop:pent} give~(a). Since $\N_{q^{2t}/q^2}(\eta)=-B/B^q$ equals $1$ precisely when $B+B^q=0$, Theorem~\ref{thm:intro-mu} gives~(b). For~(c), $\N_{q^{2t}/q}(\gamma)$ generates $\F_q^*$ and $\N_{q^{2t}/q^2}(\gamma^{q^t-1})=\N_{q^{2t}/q^2}(\gamma)^{q-1}$ has order $q+1>2$. Finally $\eta=\gamma^{q^t-1}$ has order $q^t+1>4$, so $\eta\ne-1$ and $\Delta=\gamma(1+\eta^2)\ne0$.
\end{proof}

If $j$ is odd, $t\ge4$ and $p_{j,\zeta,\eta}$ is scattered, then $\chi_{P^t}$ is irreducible and its roots satisfy $B+B^q=0$ by Proposition~\ref{prop:pair}(ii). By Theorem~\ref{thm:intro-mu}, $\mu=4$ and the graph is equivalent to that of a quadrinomial of the form given there.

\begin{example}\label{ex:q7}
Let $q=7$, $t=5$, $j=2$, $\zeta=2$ and $\eta=\iota$, where $\iota\in\F_{49}$ and $\iota^2=-1$. Then $\eta\in E_1\cap \F_{q^2}$ and $\N_{q^{2t}/q}(2)=2^{10}=2\ne1$ in $\F_7$. Moreover $\N_{q^{2t}/q^2}(\iota)=\iota^5=\iota\ne\pm1$. All the quantities in~\eqref{eq:pent-intro} lie in $\F_{q^2}$, where $x\mapsto x^{q^{\pm2}}$ is the identity. Thus $\Delta=2(1+\iota)$, $\alpha=\delta=1/(1+\iota)$, $\alpha^{q^t}=\delta^{q^t}=\iota/(1+\iota)$ and $\kappa=1/4$. Multiplying $p_{2,2,\iota}$ by $(1+\iota)^2=2\iota$ gives
$$
2\iota X^{7^2}-4\iota X^{7^3}+(1-\iota)X^{7^5}+2X^{7^7}+4\iota X^{7^8},
$$
which is scattered over $\F_{7^{10}}$ with $\mu=5$ by Theorem~\ref{thm:intro-pent}.
\end{example}

\subsection{Inequivalence to known quadrinomials}
For even $t$ we compare $F_{j,u,c}$ with the quadrinomials of Giannoni, Grimaldi, Longobardi and Timpanella~\cite[Eq.~(3)]{GGLT}, which include those of~\cite{LMTZ,LZ21,SZZ}. For $1\le j<2t$ coprime to $2t$, $m\in\F_{q^t}^*$ and $\omega\in\F_{q^{2t}}^*$, put
\begin{equation}\label{eq:B29}
\psi_{m,\omega,j}(X)=m\bigl(X^{q^j}-\omega^{1-q^{t+j}}X^{q^{t+j}}\bigr)+X^{q^{t-j}}+\omega^{1-q^{-j}}X^{q^{-j}} .
\end{equation}
Here $\omega$ denotes the parameter $h$ of~\cite{GGLT}. Since $j$ is odd, $j(t\pm1)\equiv t\pm j\pmod{2t}$. We allow arbitrary nonzero $m,\omega$ in the indicated fields in both odd and even characteristic.

The index pairs $(j,t+j)$ and $(-j,t-j)$ give $\F_{q^t}$-semilinear maps on $\F_{q^{2t}}$ with respect to $x\mapsto x^{q^j}$ and $x\mapsto x^{q^{-j}}$, respectively. If both kernels are nonzero, they are lines $x\F_{q^t},y\F_{q^t}$. The ratio $(x/y)^{1-q^t}\in E_1$ is independent of the generators and unchanged by scaling the input or output. Exchanging the components inverts it.

\begin{proposition}\label{prop:gglt}
Let $t\ge4$ be even and let $F_{j,u,c}$ be scattered. If $U_{F_{j,u,c}}$ is semilinearly equivalent to the graph of some $\psi_{m,\omega,j'}$, then
\begin{equation}\label{eq:B35}
-u^{1-q^t}\in E_1^{q^2+1}.
\end{equation}
\end{proposition}

\begin{proof}
Since field automorphisms preserve the family~\eqref{eq:B29}, we may assume linear equivalence. Take $W(u,P)$ as in the proof of Theorem~\ref{thm:intro-mu} and $A\in\GL(2,\F_{q^{2t}})$ sending it to the graph of $\psi_{m,\omega,j'}$. Only the classes $\pm j'$ modulo $t$ occur in~\eqref{eq:B29}. As $t-1>2$, Lemma~\ref{lem:projection}(ii) forces the first row of $A$ to have rank one.

By Lemma~\ref{lem:projection}(i) its kernel is one of the two $P^2$-invariant lines, the axes in the basis $e_1,Pe_1$. These give $f$ in~\eqref{eq:trace-map} and $f^{-1}$ up to input and output scalings, since neither map nor~\eqref{eq:B29} has a linear term.

Here $w=-cu^{q^t}\notin\F_{q^t}$ and $f^{-1}(x+wy)=x^{q^{-j}}+uy^{q^j}$ for $x,y\in\F_{q^t}$. In the order $(j,-j)$ the component kernels of $f$ are $u\F_{q^t},\F_{q^t}$, and those of $f^{-1}$ are $\F_{q^t},w\F_{q^t}$. Both ratios equal $u^{1-q^t}$ since $uw\in\F_{q^t}^*$. The supports force $j'\equiv\pm j\pmod t$.

The two components of $\psi_{m,\omega,j'}$ must therefore have nonzero kernels. Their generators satisfy
$$
 x^{1-q^t}=\omega^{q^{-j'}-q^t},\qquad
 y^{1-q^t}=-\omega^{1-q^{j'}}.
$$
Taking $\N_{q^{2t}/q^t}$ in the first identity gives $\epsilon^{q^{-j'}}=\epsilon$ for $\epsilon=\omega^{q^t+1}$, so $\epsilon\in\F_q^*$. Choose $a\in\F_{q^2}^*\subseteq\F_{q^t}^*$ with $a^2=\epsilon$ and put $v=\omega/a\in E_1$. Since $j'$ is odd, $a^{q^{j'}}=a^{q^{-j'}}=a^q$ and $q^2+1$ divides $q^{2j'}+1$. Comparing the ratios in the two possible orders gives
$$
 \left(-u^{1-q^t}\right)^{\!\pm1}
 =\frac{\omega^{q^{j'}}\omega^{q^{-j'}}}{\epsilon}
 =\bigl(v^{q^{-j'}}\bigr)^{q^{2j'}+1}\in E_1^{q^2+1}.
$$
This proves~\eqref{eq:B35}.
\end{proof}

\begin{corollary}\label{cor:even-new}
Let $q>2$, let $t\ge4$ be even and let $\gamma$ generate $\F_{q^{2t}}^*$. For every $j$ coprime to $t$, the quadrinomial
$$
 \Tr(\gamma^2X)^{q^j}+\gamma^{q^t+3}\,\Tr(X)^{q^{-j}}
$$
is scattered and semilinearly inequivalent to all monomials and binomials. If $q$ is odd or $t\equiv2\pmod4$, it is also inequivalent under $\Gamma\mathrm L$ to all quadrinomials in~\eqref{eq:B29}.
\end{corollary}

\begin{proof}
Take $u=\gamma^{2q^t}\notin\F_{q^t}$ and $c=\gamma^{q^t+1}$, a generator of $\F_{q^t}^*$. Then $\N_{q^t/q}(c)\ne1$ and $-cu^{q^t+1}=-c^3$ is not a $(q+1)$-st power in $\F_{q^t}$ since $-1$ is such a power and $q+1\nmid3$. As $j$ is odd, $q+1\mid q^j+1$. Theorem~\ref{thm:intro-mu} gives scatteredness and $\mu=4$ for $F_{j,u,c}$, excluding monomials and binomials.

Now $u^{1-q^t}=(\gamma^{q^t-1})^2$ is the square of a generator of $E_1$. For odd $q$, $q^t+1\equiv2\pmod4$, so $-u^{1-q^t}$ is a nonsquare in $E_1$ and $E_1^{q^2+1}\subseteq E_1^2$. For even $q$ and $t\equiv2\pmod4$, $-u^{1-q^t}$ generates $E_1$ and $q^2+1\mid |E_1|$. In either case Proposition~\ref{prop:gglt} excludes~\eqref{eq:B29}.
\end{proof}

\subsection{Trinomials over \texorpdfstring{$\F_{q^6}$}{the degree-six extension}}\label{sec:tri}
Let $t=3$, $Q=q^3$ and $N=\N_{q^6/q^2}$. In~\eqref{eq:pair} take $j=2$ and $b=v\zeta$ with $v\in E_1\setminus\{1\}$. Write
\begin{equation}\label{eq:tri-pair}
 T_{\zeta,v}=\{(z+\zeta z^{q^2},(z+v\zeta z^{q^2})^Q):z\in\F_{q^6}\},\qquad d=N(\zeta).
\end{equation}
Since $\eta=-v\zeta^{1-Q}$, Proposition~\ref{prop:pair} gives maximum scatteredness precisely when $d^{q+1}\ne1$ and $N(v)\ne d^{q-1}$. Then $T_{\zeta,v}=U_f$, where substituting $X=z+\zeta z^{q^2}$ verifies
\begin{equation}\label{eq:tri-pol}
 (1+d) f(X)^Q=(1+vd)X+\zeta(v-1)X^{q^2}-\zeta^{1+q^2}(v-1)X^{q^4}.
\end{equation}
Both coordinate maps are bijective since $d,dN(v)\ne-1$. Also $1+vd\ne0$, as $v^{Q+1}=1$ and $d^{Q+1}\ne1$.

Every maximum scattered $W(u,P)$ with $t=3$ occurs this way up to equivalence. Choose $j\in\{2,4\}$ congruent to $\ell$ modulo $3$ and $C\in\F_{q^6}^*$ with $N(C)=B$, a root of $\chi_{P^3}$. On the $\F_{q^3}$-plane $\F_{q^6}$ the cube of $z\mapsto Cz^{q^j}$ is multiplication by $B$. Thus Lemma~\ref{lem:irred}(ii) and Proposition~\ref{prop:pair} give~\eqref{eq:pair} with $\zeta=C/u$ and $b=v\zeta$, $v=u^{1-Q}$. For $j=4$, replacing $z$ by $z^{q^2}$ and scaling the coordinates gives $T_{1/\zeta,1/v}$.

\begin{proposition}\label{prop:tri}
For $c\in\F_{q^6}^*$ let $S=N(c)$ and $f_c(X)=X^q+X^{q^3}+cX^{q^5}$. Its graph is equivalent to a maximum scattered $W(u,P)$ if and only if
$$
 S\ne1\qquad\text{and}\qquad (c-S)^{Q+1}=(c-1)^{Q+1}.
$$
\end{proposition}
\begin{proof}
Suppose the conditions hold and put $w=(c-S)/(c-1)$, $\zeta=-1/c^q$ and $v=w^{q^5}\in E_1\setminus\{1\}$. Direct substitution gives
$$
 f_c(z+\zeta z^{q^2})=(1-c^{-q^2})(z+v\zeta z^{q^2})^Q.
$$
Write $R=N(w)$ and $T=\Tr_{q^6/q^2}(w)$. Expanding $N(w-S)=S N(w-1)$ and cancelling $1-S$ gives $T=1+S+R/S$. Since $w^Q=w^{-1}$, we obtain
$$
 0\ne N(1-w)=1-T+R(T^q-1)=(S^{q+1}-1)(R/S-1/S^q).
$$
Thus $d=-1/S^q$ and $N(v)=R^q$ satisfy both conditions for $T_{\zeta,v}$, and scaling its second coordinate gives $U_{f_c}$.

Conversely, let $f,g$ have only odd indices. A linear equivalence of their graphs gives $g(Ax+Bf(x))=Cx+Df(x)$. As $g(Bf(x))$ has only even indices, $g(Ax)=Df(x)$. Thus $g$ is obtained by input and output scalings from $f$ if $A\ne0$, and from $f^{-1}$ otherwise. Swapping coordinates in~\eqref{eq:tri-pair} replaces $(\zeta,v)$ by $((v\zeta)^Q,v)$, and replacing $z$ by $\lambda z$ absorbs input scaling into $\zeta$. Hence $f_c(z+\zeta z^{q^2})=k(z+v\zeta z^{q^2})^Q$ for some admissible $\zeta,v$ and $k\ne0$. Comparing coefficients gives $\zeta=-1/c^q$, so $d=-1/S^q$ forces $S\ne1$. We then get $k=1-c^{-q^2}$ and $v^Q=((c-S)/(c-1))^{q^2}$.
\end{proof}

For odd $q$ and $c^2+c=1$ as in~\cite{CMZ,MMZ}, we have $S=c^3=2c-1\ne1$, $w=-1$ and $f_c(z+\zeta z^{q^2})=-c(z-\zeta z^{q^2})^Q$ with $\zeta=-1/c^q$.

For even $q$ take $c\in\mathcal C$ as in~\cite[Theorem~2.9]{BLMT}, using the arXiv numbering. Then $c\notin\F_{q^2}$, $S\ne1$ by~\cite[Lemma~3.5(ii)]{BLMT}, and $F_1(c)=F_2(c)=0$ for the polynomials in~\cite[(3), (4)]{BLMT}. Write $c_i=c^{q^i}$ and $D_c=(c-S)^{Q+1}-(c-1)^{Q+1}$. Expanding gives
$$
\begin{aligned}
 c_0c_2c_3(1+c_1c_3)\bigl(c_4D_c+c_0F_1(c)^q\bigr)
 &=(1+c_3)F_2(c)\\
 &\quad +(1+c_3+c_0c_1c_2+c_0c_2c_3)F_1(c).
\end{aligned}
$$
As $c_1c_3=1$ would imply $c\in\F_{q^4}\cap\F_{q^6}=\F_{q^2}$, we have $D_c=0$, as required. For $X^{q^5}+X^{q^3}+cX^q$ use $j=4$, $\zeta=-1/c^{q^5}$ and $b=w^q\zeta$ in~\eqref{eq:pair}, with $w=(c-S)/(c-1)$.

Some known trinomials are standard forms of quadrinomials~\cite{BZZ,LZ24}. In fact, every scattered $\psi=\psi_{m,\omega,j}$ in~\eqref{eq:B29} with $\omega^{Q+1}\in\F_q^*$ also occurs here. Its components $L_1,L_2$ at indices $j,-j$ modulo $3$ have kernels $x\F_{q^3},y\F_{q^3}$ with
$$
 x^{1-Q}=\omega^{q^{-j}-Q},\qquad y^{1-Q}=-\omega^{1-q^j}.
$$
The right sides belong to $E_1$, and the lines are distinct by scatteredness. For $S=L_1(y)$ and $R=L_2(x)$ we have $S^{1-Q}=-\omega^{1-q^{3+j}}$ and $R^{1-Q}=\omega^{1-q^{-j}}$. Thus $u=x/y$ and $w=R/S$ satisfy $(uw)^{1-Q}=(\omega^{Q+1})^{q^j-1}=1$. Hence $\psi(yX)/S$ has form~\eqref{eq:trace-map} with $P(z_1,z_2)=(uwz_2^{q^{-j}},z_1^{q^{-j}})$.

\begin{proof}[Proof of Theorem~\ref{thm:intro-tri}]
Put $r=N(v)$ and take $d^{q+1}\ne1$ and $r\ne\pm d^{q-1}$. Then $f$ in~\eqref{eq:tri-pol} is scattered and Theorem~\ref{thm:intro-mu} gives $\mu(U_f)=3$. In Proposition~\ref{prop:pair} we have $B=N(\zeta u)$ and $v=u^{1-Q}$, so $B/B^q=rd^{1-q}\ne-1$. Hence $P^2$ fixes no line by the odd-$t$ argument in Theorem~\ref{thm:intro-mu}. Lemma~\ref{lem:projection} now forces index $3$ for both ranks. Field automorphisms preserve the support.

Let $a=\Tr_{q^6/q^2}(v)$. Since $v^Q=v^{-1}$, for $h\in\F_{q^2}$ we have
$$
 H(h):=\frac{N(1+vh)}{N(v-1)}=\frac{1+ah+ra^qh^2+rh^3}{N(v-1)}.
$$
For $f$ and $f^{-1}$, write $b_i$ for the coefficient at index $i$. By~\eqref{eq:tri-pol} the triple $(N(b_1^Q),N(b_3^Q),N(b_5^Q))$ is proportional to $(-h^2,H(h),h)$ with $h=d$ for $f$ and $h=e=(dr)^q$ for $f^{-1}$. Scalings multiply these norms by a common factor since all indices are odd. By the equivalence argument in Proposition~\ref{prop:tri}, it therefore suffices to require, for both $h=d,e$,
\begin{equation}\label{eq:MMZ}
 H(h)\notin\{\pm h,\pm h^2\},\qquad H(h)^2\ne-h^3.
\end{equation}
Indeed, in the first family of Theorem~\ref{thm:intro-tri} the middle coefficient agrees up to sign with an outer coefficient. In the second its square is the product of the outer coefficients. All tests are invariant under field automorphisms.

For fixed $v$, the plus sign in the first family requires $H(h)=h$ or $H(h)=-h^2$. Cancelling $1+h$ gives, respectively,
$$
 L(h)=1+hra^q+h(h-1)r=0,\qquad M(h)=1-h+ha+h^2r=0.
$$
Since $L(e)^q=M(d)$ and $M(e)^q=L(d)$, these exclude at most four values of $d$. The other two cubics and the sextic in~\eqref{eq:MMZ} exclude at most $3+3+5$ more values for each of $h=d,e$. Indeed, $d\mapsto e$ is bijective and the sextic has the already excluded root $-1$ since $H(-1)=-1$. Thus at most $(q+1)+2(q-1)+4+22=3q+25$ values of $d$ are forbidden. For $q\ge7$ this leaves at least $q^2-3q-26>0$ choices for each $v\in E_1\setminus\{1\}$. Take any such $d$ and any $\zeta$ of norm $d$.

For $q=3,4,5$, choose $v\in\F_{q^6}^*$ of the indicated order. The table entries and the conditions $d^{q+1}\ne1$, $r\ne\pm d^{q-1}$ and~\eqref{eq:MMZ} can be verified computationally in $\F_{q^6}$.
$$
\begin{array}{c|c|c|c|cc}
 q&\mathrm{ord}(v)&d&e&H(d)&H(e)\\ \hline
 3&14&a&d-1&-1&1\\
 4&5&v^2+v^3&1+v^4&v^3&v^4\\
 5&6&1+v&v-2&2&1
\end{array}
$$
For $q=3$, $r=-1$ and $a^2=a+1$ since $-a$ is the sum of the powers of $-v$ with exponents $1,2,4$ and $-v$ has order seven. For $q=4,5$ we have $v\in\F_{q^2}$, so $r=v^3$ and $H(h)=((1+vh)/(v-1))^3$.

To count linear orbits, divide the last and first coefficients on the right of~\eqref{eq:tri-pol} by the second. The ratios $-\zeta^{q^2}$ and $(1+vd)/(\zeta(v-1))$ determine $\zeta$ and then $v$, since $d\ne-1$. Replacing $X$ by $\lambda X$ multiplies $\zeta$ by $\lambda^{q^2-1}$, preserving $(v,d)$. Conversely, any two choices of $\zeta$ of norm $d$ differ by such a factor. By the equivalence argument in Proposition~\ref{prop:tri}, the only remaining identification comes from inversion, which exchanges $(v,d)$ and $(v,e)$. The test is symmetric in $d,e$ since $(er)^q=d$ and $e^{q-1}=r^2/d^{q-1}$. Also $e\ne d$ since $r\ne d^{q-1}$. For $q\ge7$ the $q^3$ choices of $v$ therefore give at least $q^3(q^2-3q-26)/2$ distinct linear orbits.
\end{proof}

For $q=3,4,5,7,8$, one can verify computationally that the above test yields $12$, $176$, $494$, $4274$ and $11376$ linear orbits, respectively. It suffices to count the pairs $(v,d)\in(E_1\setminus\{1\})\times\F_{q^2}^*$ satisfying $d^{q+1}\ne1$, $r\ne\pm d^{q-1}$ and~\eqref{eq:MMZ} for both $h=d,e$, and divide by two.

If we only exclude polynomials missing index $3$ and $X^{q^s}+X^{q^3}+cX^{q^{6-s}}$, the bound is $q^3(q^2-3q-4)/2$ for $q\ge5$. For this weaker exclusion there is a uniform choice of parameters. For odd $q$ take $v,d$ of orders $2(q^2-q+1),2(q+1)$, respectively. Then $r=-1$, $d^{q+1}=-1$ and $d^{q-1}\ne\pm1$. Also $a\notin\F_q$, since otherwise $v$ would satisfy the cubic $X^3-aX^2+ra^qX-r$ over $\F_q$, whereas its order gives degree six. Since $d-d^{-1}\in\F_q$, both $L(d)/d$ and $M(d)/d$ are nonzero. For even $q$ take $v$ of order $q+1$ and $d=1+v$. Then $r=v^3\ne v^{-1}=d^{q-1}$ and $d^{q+1}=v+v^{-1}\ne1$. Since $Z=(1+vd)/(v-1)$ satisfies $Z^{q-1}=v^{-1}$, we have $H(d)=Z^3\notin\{d,d^2\}$.

\section{Sums of iterates for every scattering order}\label{sec:iterates}

\subsection{The construction}
Let $h\ge2$, $r\ge h+1$ and $n>h+1$, and assume $(h+1)\mid rn$. Put
\begin{equation}\label{eq:params}
t=\frac n{\gcd(h+1,n)},\qquad a=\frac{h+1}{\gcd(h+1,n)},\qquad r=aR,
\end{equation}
where $R\in\mathbb Z$ since $a\mid rt$ and $\gcd(a,t)=1$. For $b\in\F_{q^n}^a$, $z\in\F_{q^t}^R$ write $b\otimes z=(b_1z,\dots,b_az)\in\F_{q^n}^r$. Let $\theta(x)=x^q$ on $\F_{q^t}$ and $P(z)=Mz^q$ with $M\in\GL(R,\F_{q^t})$. For $D\ge0$ and $b_0,\dots,b_D\in\F_{q^n}^a$ put
\begin{equation}\label{eq:Ub}
f_b(z)=\sum_{i=0}^Db_i\otimes P^iz,\qquad U_b(P)=f_b(\F_{q^t}^R)\subseteq \F_{q^n}^r .
\end{equation}
The domain has dimension $Rt=rn/(h+1)$ over $\F_q$. For $a=1$ we recover~\eqref{eq:Ub-intro}. If $P$ is irreducible, $K=\F_q[P^t]\subseteq\Mat_R(\F_{q^t})$ acts on the target by $H\mapsto I_a\otimes H$. In the model of Lemma~\ref{lem:irred}(iv), $P^s$ is a unit times $\theta^s$. For $R=1$ this follows from $P=c\theta$ with $c\in\F_{q^t}^*$ and $K=\F_q$. Thus the Moore matrix of an $\F_q$-basis of $\F_{q^t}$ expresses each $K$-linear map $\F_{q^t}^R\to\F_{q^n}^r$ uniquely as $\sum_{s=0}^{t-1}x_sP^s$, $x_s\in(\F_{q^n}\otimes_{\F_q}K)^a$. Expanding in powers of $P^t$ gives~\eqref{eq:Ub} with $D=tR-1$, the auxiliary field model of~\cite{GN}.

\subsection{A determinant criterion}
Let $e_0,\ldots,e_{t-1}$ be the standard row vectors of length $t$. Define $\Lambda_X\in\Mat_t(\F_q[X])$ by $e_j\Lambda_X=e_{j+1}$ for $0\le j<t-1$ and $e_{t-1}\Lambda_X=Xe_0$, so $\Lambda_X^t=XI_t$. Write $b_i=(b_{i,1},\ldots,b_{i,a})$. For $v\in\F_{q^n}^{h+1}$ define $M_v(X)\in\Mat_{an}(\F_{q^n}[X])$ with $h+1$ blocks of $t$ columns. In row $(d,s)$, $1\le d\le a$, $0\le s<n$, and block $1\le p\le h+1$ put
\begin{equation}\label{eq:Av}
 v_p^{q^s}e_{s\bmod t}\sum_{i=0}^D b_{i,d}^{q^s}\Lambda_X^i .
\end{equation}
Here $an=(h+1)t$. Normalize $\det M_v(X)$ to a monic polynomial $\Delta_v$, taking $\Delta_v=0$ if the determinant vanishes identically.

\begin{theorem}\label{thm:det}
We have $\Delta_v\in \F_q[X]$, and every exponent $e$ with $[X^e]\Delta_v\ne0$ satisfies
\begin{equation}\label{eq:A13}
\frac{(h+1)(a-1)}2\le e\le (h+1)D-\frac{(h+1)(a-1)}2 .
\end{equation}
For $R\ge2$ and $P$ irreducible, put $p=\chi_{P^t}\in\F_q[X]$. Then $U_b(P)$ is maximum $h$-scattered if and only if $p\nmid\Delta_v$ for every $\F_q$-independent $v$. If all such $\Delta_v$ are nonzero, this holds for every irreducible $P(z)=Mz^q$ with $M\in\GL(R,\F_{q^t})$ and $R>(h+1)(D-a+1)$.
\end{theorem}

\begin{proof}
Apply the $q$-Frobenius to the coefficients of $M_v(X)$ and multiply each column block on the right by $\Lambda_X$. This sends row $(d,s)$ to the original row $(d,s+1\bmod n)$, with an extra factor $X$ when $s\equiv t-1\pmod t$. There are $an/t=h+1$ such rows. Since $\det\Lambda_X=(-1)^{t-1}X$, the two determinants before the block multiplications agree up to sign. Their monic normalizations coincide, so $\Delta_v\in\F_q[X]$.

Expand by multilinearity in the rows, choosing one $i$ per row in~\eqref{eq:Av}. At fixed $s$ the $a$ choices must be distinct, since two rows with the same $i$ are proportional. Their sum lies between $a(a-1)/2$ and $aD-a(a-1)/2$. An entry from internal index $j=s\bmod t$ to $l=(j+i)\bmod t$ contributes $X^{(j+i-l)/t}$. In each determinant product the internal row and column indices have equal sums, so the exponent is the sum of all choices divided by $t$. Summing the bounds over $s$ proves~\eqref{eq:A13}.

By Lemma~\ref{lem:scalar}, $U_b(P)$ is maximum $h$-scattered if and only if for each $\F_q$-independent tuple $v$ the map
$$
 (\F_{q^t}^R)^{h+1}\longrightarrow\F_{q^n}^r,\qquad (z_1,\ldots,z_{h+1})\longmapsto\sum_{p=1}^{h+1}v_p f_b(z_p)
$$
is bijective. Indeed, the dimensions agree and bijectivity forces $f_b$ to be injective. By Lemma~\ref{lem:irred}(iv) this map is $K$-linear from $(\F_{q^t}\otimes_{\F_q}K)^{h+1}$ to $(\F_{q^n}\otimes_{\F_q}K)^a$. Embed $K$ in an algebraic closure $\Omega$ by sending $P^t$ to a root $B$ of $p$. Extend scalars via this embedding and use, for $m=t,n$,
$$
 \F_{q^m}\otimes_{\F_q}\Omega\longrightarrow\Omega^m,\qquad x\otimes y\longmapsto(x^{q^s}y)_{0\le s<m}.
$$
The inclusion from $t$ to $n$ repeats coordinate $s\bmod t$ at position $s$. On $\Omega^t$, $P=c\theta$ is a cyclic shift with nonzero weights of product $B$. A diagonal change of basis moves all weights to the last position, giving $\Lambda_B$. Repeat the same diagonal scalings periodically in each target block. This preserves the inclusion and all diagonal multiplications. The resulting matrix is precisely $M_v(B)$ by~\eqref{eq:Av}. Thus bijectivity amounts to $\Delta_v(B)\ne0$, or $p\nmid\Delta_v$. For the last assertion, $p(0)\ne0$ and after removing $X^{(h+1)(a-1)/2}$ the degree is at most $(h+1)(D-a+1)<R$.
\end{proof}

\subsection{An explicit choice of coefficients}
Let $n=(h+1)t$, $h,t\ge2$ and $g=\gcd(h+1,t)$. Fix a basis $\lambda_0,\ldots,\lambda_{g-1}$ of $\F_{q^n}$ over $\F_{q^{n/g}}$. Choose $\beta\in\F_{q^{h+1}}$ of degree $h+1$ over $\F_q$ with minimal polynomial $\pi\in\F_q[X]$ and put $\pi_i(X)=\pi(X)/(X-\beta^{q^i})$ for $0\le i\le h$. For $M\in\GL(r,\F_{q^t})$ define $P(z)=Mz^q$ on $\F_{q^t}^r$ and $\widetilde P(x)=Mx^q$ on $\F_{q^n}^r$. With $P^t$ acting as a matrix on $\F_{q^n}^r$ as in Theorem~\ref{thm:intro-explicit}, we have $\widetilde P^t(x)=P^t x^{q^t}$.

\begin{theorem}\label{thm:explicit}
If $P$ is irreducible and $r>(h+1)\bigl(th+h+g-1\bigr)$, then $P^t-\beta I$ is invertible on $\F_{q^n}^r$ and
\begin{equation}\label{eq:A26}
\Bigl\{\sum_{i=0}^{h}\widetilde P^{\,i}\Bigl((P^t-\beta I)^{-1}\sum_{j=0}^{g-1}\lambda_jP^jz\Bigr):z\in \F_{q^t}^r\Bigr\}\subseteq\F_{q^n}^r
\end{equation}
is maximum $h$-scattered. For $g=1$ and $\lambda_0=1$, this is the subspace in Theorem~\ref{thm:intro-explicit}.

\end{theorem}

\begin{proof}
Since $\deg\pi=h+1<r=\deg\chi_{P^t}$, Lemma~\ref{lem:irred} gives $\pi(P^t)\in\F_q[P^t]^*$, so every $P^t-\beta^{q^i}I$ is invertible. The identity $P^tM=M(P^t)^{(q)}$, with entrywise $q$-th powers, shows that $\widetilde P$ commutes with the matrix $P^t$. Thus the parametrization in~\eqref{eq:A26} and its product by $\pi(P^t)$ are respectively
$$
 \sum_{i,j}\lambda_j^{q^i}(P^t-\beta^{q^i}I)^{-1}P^{i+j}z,\qquad
 \sum_{i,j}\lambda_j^{q^i}\pi_i(P^t)P^{i+j}z ,
$$
where $0\le i\le h$, $0\le j<g$. The first sum gives the specialization. The second has the form~\eqref{eq:Ub} with $a=1$ and $D\le th+h+g-1$. By Theorem~\ref{thm:det} it suffices to prove $\Delta_v\ne0$ for each $\F_q$-independent $v$. Fix such a tuple.

Since $\Lambda_X^t=XI_t$, row $s$ in column block $p$ of~\eqref{eq:Av} is now
\begin{equation}\label{eq:A29}
v_p^{q^s}e_{s\bmod t}\sum_{i=0}^{h}\sum_{j=0}^{g-1}\lambda_j^{q^{i+s}}\pi_{i+s}(X)\Lambda_X^{i+j},
\end{equation}
since raising the coefficients of $\pi_i$ to the $q^s$-th power gives $\pi_{i+s}$, with subscript modulo $h+1$.

Set $X=\gamma=\beta^{q^{h}}$. Then $\pi_{i'}(\gamma)\ne0$ only for $i'\equiv h\pmod{h+1}$. For $s=\nu(h+1)+i_0$ with $0\le i_0<h+1$, only the term with $i=h-i_0$ in~\eqref{eq:A29} is nonzero, and since $e_{s\bmod t}=\gamma^{-\lfloor s/t\rfloor}e_0\Lambda_\gamma^s$, the row is a nonzero multiple of $(v_1^{q^s}W_\nu,\dots,v_{h+1}^{q^s}W_\nu)$, where
$$
W_\nu=\sum_{j=0}^{g-1}\lambda_j^{q^{\nu(h+1)+h}}e_0\Lambda_\gamma^{\nu(h+1)+h+j},\qquad0\le\nu<t .
$$
For fixed $\nu$, the Moore matrix $(v_p^{q^{\nu(h+1)+i_0}})_{i_0,p}$ is nonsingular. Thus these $h+1$ rows span one copy of $\langle W_\nu\rangle_{\F_{q^n}}$ in each block. It remains to prove independence of the $W_\nu$.

Write $a_\nu=\nu(h+1)+h$. The starting positions $a_\nu\bmod t$ run through the residues congruent to $h$ modulo $g$, so the distinct cyclic intervals of length $g$ starting there partition $\mathbb Z/t\mathbb Z$. Fix one such interval. The rows supported on it have $\nu=\nu_0+mt/g$, $0\le m<g$, with $0\le\nu_0<t/g$. Put $Q=q^{n/g}$. Since $a_\nu=a_{\nu_0}+mn/g$ and $\Lambda_\gamma^t=\gamma I$, their coordinates in the basis $e_0\Lambda_\gamma^{a_{\nu_0}+j}$, $0\le j<g$, are
$$
 \gamma^{m(h+1)/g}\bigl((\lambda_j^{q^{a_{\nu_0}}})^{Q^m}\bigr)_{0\le j<g}.
$$
These are independent by the Moore determinant over $\F_Q$, since the $\lambda_j$ form a basis over $\F_Q$. Thus $\Delta_v(\gamma)\ne0$, as required.
\end{proof}

Taking $g=1$ proves Theorem~\ref{thm:intro-explicit}, since $(h+1)(th+h)=h(h+1)(t+1)$.

\begin{corollary}\label{cor:explicit-general}
In~\eqref{eq:params} put $g=\gcd(h+1,t)$ and let $P(z)=Mz^q$ be irreducible on $\F_{q^t}^R$, $M\in\GL(R,\F_{q^t})$. If $R>(h+1)(th+h+g-1)$, Theorem~\ref{thm:explicit} with $(an,R)$ in place of $(n,r)$ gives a maximum $h$-scattered subspace of $\F_{q^n}^r$ by restriction of scalars.
\end{corollary}

\begin{proof}
As $an=(h+1)t$, an $\F_{q^n}$-basis of $\F_{q^{an}}$ identifies $\F_{q^{an}}^R$ with $\F_{q^n}^{aR}$. The dimension remains $Rt=rn/(h+1)$ and the directness in Lemma~\ref{lem:scalar} still holds for scalars in $\F_{q^n}$.
\end{proof}

\begin{corollary}\label{cor:mrd}
Let $U$ be any of the subspaces of Theorem~\ref{thm:explicit} or Corollary~\ref{cor:explicit-general}, and put $N=rn/(h+1)$. A matrix $G\in\Mat_{r\times N}(\F_{q^n})$ whose columns form an $\F_q$-basis of $U$ generates an $\F_{q^n}$-linear MRD code of length $N$, dimension $r$ and minimum rank distance $n-h$. Its dual is MRD of dimension $N-r$ and minimum rank distance $h+2$.
\end{corollary}

\begin{proof}
Since $N\ge n$, this follows from the scattered subspace correspondence~\cite{ZZ,MNT} and MRD duality~\cite{Del,Gab}. For the columns take the images of an $\F_q$-basis of $\F_{q^t}^R$ under~\eqref{eq:A26}, using the coordinates of Corollary~\ref{cor:explicit-general} if $a>1$.
\end{proof}

\subsection{Endomorphisms and indecomposability}
For an $\F_q$-subspace $U$ of $\F_{q^n}^r$ put
$$
\cA(U)=\{G\in\Mat_r(\F_{q^n}):GU\subseteq U\}.
$$
This contains the $\F_q$-scalars. For irreducible $P$, each $H\in\F_q[P^t]$ commutes with $P$, so $(I_a\otimes H)f_b(z)=f_b(Hz)$ and
\begin{equation}\label{eq:A19}
\{I_a\otimes H:H\in \F_q[P^t]\}\subseteq\cA(U_b(P)),\qquad \F_q[P^t]\cong\F_{q^R}.
\end{equation}
This field distinguishes our spaces from those of~\cite{BGM}.

\begin{proposition}\label{prop:BGM}
In~\eqref{eq:params} let $t<n$ and $r=(h+1)k$. Suppose $P(z)=Mz^q$, $M\in\GL(R,\F_{q^t})$, is irreducible and $U_b(P)$ is maximum $h$-scattered. For $N\in\GL(k,\F_{q^n})$ and $\rho(x)=x^{q^s}$ on $\F_{q^n}$ with $\gcd(s,n)=1$, put
$$
W=\bigl\{\bigl(x,x^\rho,\dots,x^{\rho^{h-1}},x^{\rho^h}+Nx^{\rho^{h+1}}\bigr):x\in \F_{q^n}^k\bigr\}\subseteq \F_{q^n}^r .
$$
Then $U_b(P)$ and $W$ are not semilinearly equivalent. This applies to the subspaces of~\cite[Theorem~2.1]{BGM}, for which $\rho(x)=x^q$ and $N$ is a monomial matrix.
\end{proposition}

\begin{proof}
A semilinear equivalence would conjugate the endomorphism algebras and preserve the $\F_q$-scalars setwise. By~\eqref{eq:A19}, $\cA(W)$ would contain a field of degree $R=(n/t)k>k$ over $\F_q$. We show that every element of $\cA(W)$ satisfies a polynomial of degree $k$ over $\F_q$, a contradiction for a generator of this field.

Write $w(x)$ for the displayed parametrization. For $G\in\cA(W)$ define $\Psi\colon\F_{q^n}^k\to\F_{q^n}^k$ by $Gw(x)=w(\Psi(x))$. Every block of $Gw(x)$ is a sum of terms $C_i x^{\rho^i}$ with $C_i\in\Mat_k(\F_{q^n})$ and $0\le i\le h+1$. The indices $h,h+1$ occur together since $N$ is invertible. As $n/t\ge2$ divides both $n$ and $h+1$, we have $n\ge h+3$. The second block $\Psi(x)^\rho$ therefore excludes index $h+1$ in the first block $\Psi(x)$, hence also $h$. If the largest index in $\Psi$ were $0<i<h$, the block $\Psi(x)^{\rho^{h-i}}$ would have index $h$ without $h+1$. Thus $\Psi(x)=Cx$. Comparing the last two indices in the last block gives $YN=NY^\rho$ for $Y=C^{\rho^h}$. Since $W$ spans, $G\mapsto Y$ embeds $\cA(W)$ into $\Mat_k(\F_{q^n})$ as an $\F_q$-algebra. The characteristic polynomial of $Y$ is fixed by $\rho$ and annihilates $G$, as required.
\end{proof}

By Theorem~\ref{thm:explicit} and its proof, $\pi(P^t)$ takes~\eqref{eq:A26} to~\eqref{eq:Ub} with $a=1$ and $t=n/(h+1)<n$. Hence for $(h+1)\mid r$ the spaces in~\eqref{eq:A26} are semilinearly inequivalent to those of~\cite[Theorem~2.1]{BGM}.

We call $U$ \emph{decomposable} if $\F_{q^n}^r=W_1\oplus W_2$ for nonzero $\F_{q^n}$-subspaces $W_i$ with $U=(U\cap W_1)\oplus(U\cap W_2)$, and \emph{indecomposable} otherwise. The projection onto $W_1$ along $W_2$ would be a nontrivial idempotent in $\cA(U)$, impossible for a field. Decomposability is preserved by semilinear equivalence and holds for the direct sum construction of~\cite{CMPZ21} with at least two summands.

\begin{theorem}\label{thm:endo-explicit}
Let $h\ge2$, $n=(h+1)t$ with $\gcd(h+1,t)=1$ and $t\ge h+2$, and $r>h(h+1)(t+1)$. Let $P(z)=Mz^q$ be irreducible on $\F_{q^t}^r$ with $M\in\GL(r,\F_{q^t})$, and let $U$ be the subspace of Theorem~\ref{thm:intro-explicit}. Then $\cA(U)=\F_q[P^t]\cong\F_{q^r}$. In particular, $U$ is indecomposable and, when $(h+1)\mid r$, is not semilinearly equivalent to the direct sum construction of~\cite{CMPZ21}.
\end{theorem}

\begin{proof}
Put $V=\F_{q^t}^r$ and $B=P^t\in\GL(r,\F_{q^t})$. Write $\beta_i=\beta^{q^i}$ with indices modulo $h+1$ and $W_i=(B-\beta_i I)^{-1}\in\GL(r,\F_{q^n})$. The map $f\colon V\to \F_{q^n}^r$, $f(z)=\sum_{i=0}^h W_i P^iz$, has image $U$ and is injective since $\dim_{\F_q}U=rt$. Choose $h+1$ elements of $\F_{q^t}$ independent over $\F_q$. By Lemma~\ref{lem:scalar} the corresponding multiples of $U$ sum to $\F_{q^n}^r$. Hence $U$ spans $\F_{q^n}^r$ over $\F_{q^t}$, and comparison of dimensions gives
$$
 \F_{q^n}^r=\bigoplus_{i=0}^h W_iV .
$$

Let $G\in\cA(U)$ and let $A\colon V\to V$ be the $\F_q$-linear map with $Gf=fA$. Define $G_{ij}\in\Mat_r(\F_{q^t})$ by $GW_j z=\sum_i W_iG_{ij}z$ for $z\in V$. Comparing components gives
$$
 P^i A=\sum_{j=0}^h G_{ij}P^j\qquad(0\le i\le h).
$$
Suppose $G_{0d}\ne0$ for some $d>0$ and choose $d$ maximal. Substitute the first row into row $i=h+1-d$. The term $P^iG_{0d}P^dz=Cz^{q^{h+1}}$ on the left has $0\ne C\in\Mat_r(\F_{q^t})$. All other terms on either side have indices at most $h$. Since $h+1<t$, this contradicts independence of the automorphisms of $\F_{q^t}$. Thus $A=D\in\Mat_r(\F_{q^t})$, and the same independence gives $G_{ij}=0$ for $i\ne j$ and $G_{ii}=P^iDP^{-i}$. With $D'=PDP^{-1}\in\Mat_r(\F_{q^t})$ we obtain $GW_0=W_0D$ and $GW_1=W_1D'$ as matrices over $\F_{q^n}$, since $V$ contains the standard basis of $\F_{q^n}^r$.

It follows that $W_1^{-1}W_0D=D'W_1^{-1}W_0$. Choose $s\ge1$ with $ts\equiv1\pmod{h+1}$. On $\F_{q^n}$, $x\mapsto x^{q^{ts}}$ fixes $\F_{q^t}$ pointwise and sends $\beta_i$ to $\beta_{i+1}$. Applying its powers gives
$$
 R_iD=D'R_i,\qquad R_i=(B-\beta_{i+1}I)(B-\beta_i I)^{-1}\qquad(0\le i\le h).
$$
Work over an algebraic closure in an eigenbasis of $B$, whose eigenvalues $b_1,\ldots,b_r$ are distinct of degree $r$ over $\F_q$. If $D_{jk}\ne0$ for some $j\ne k$, comparing the $(j,k)$ entries gives
$$
 m(\beta_{i+1})=c\,m(\beta_i),\qquad m(X)=\frac{b_j-X}{b_k-X},\qquad c=D'_{jk}/D_{jk}\ne0.
$$
Thus the projectivity $S=m^{-1}\circ(X\mapsto cX)\circ m$ fixes $b_j$ and sends each $\beta_i$ to $\beta_{i+1}$. Its coefficientwise Frobenius conjugate satisfies $S^{(q)}(\beta_i)=S(\beta_{i-1})^q=\beta_{i+1}$. Since $h+1\ge3$, we have $S^{(q)}=S$. Normalizing one nonzero matrix entry to $1$ gives $S\in\mathrm{PGL}(2,\F_q)$. Since $S$ is not the identity, its finite fixed points satisfy a nonzero polynomial of degree at most two over $\F_q$, contradicting $[\F_q(b_j):\F_q]=r>2$.

Consequently $D$ is diagonal in this basis, whence $D'=D$. By Lemma~\ref{lem:irred}(iii), $D\in\F_q[B]$ and $G=W_0DW_0^{-1}=D$. Conversely every element of $\F_q[B]$ commutes with $P$ and all $W_i$, so it preserves $U$. The remaining assertions follow since $r/(h+1)\ge2$ when $(h+1)\mid r$.
\end{proof}

\begin{samepage}
\section*{Declaration on the use of AI tools}
The author used Claude (Anthropic, Opus 5.5) and ChatGPT (OpenAI) to improve the exposition, check mathematical arguments, and assist in the development of proofs based on ideas provided by the author. The author assumes full responsibility for the content of the manuscript.\par
\end{samepage}

\end{document}